\pdfoutput=1
\documentclass[11pt,a4paper]{article}

\usepackage[utf8]{inputenc}
\usepackage[T1]{fontenc}
\usepackage{mathtools,amsthm}
\usepackage{newtxtext,newtxmath}
\usepackage{microtype}
\usepackage{enumitem,booktabs}
\usepackage[hidelinks]{hyperref}
\usepackage[top=27mm,bottom=28mm,left=30mm,right=30mm]{geometry}
\hypersetup{
 pdftitle={The regularity of Diophantine quadruples via arithmetic tensor geometry},
 pdfauthor={Bo He},
 pdfsubject={Arithmetic tensor geometry, simultaneous Pell equations and index bounds}
}
\allowdisplaybreaks[1]
\newtheorem{theorem}{Theorem}[section]
\newtheorem{conjecture}[theorem]{Conjecture}
\newtheorem{lemma}[theorem]{Lemma}
\newtheorem{proposition}[theorem]{Proposition}

\theoremstyle{definition}

\theoremstyle{remark}

\newcommand{\Q}{\mathbb Q}

\newcommand{\C}{\mathbb C}
\DeclareMathOperator{\avg}{avg}
\DeclareMathOperator{\Gal}{Gal}
\DeclareMathOperator{\nint}{nint}

\title{\bfseries The regularity of Diophantine quadruples\\ via arithmetic tensor geometry}
\author{Bo He\\[5pt]
\small Mathematisches Institut, Georg-August-Universit\"at G\"ottingen\\
\small 37073 G\"ottingen, Germany\\[3pt]
\small Institute of Applied Mathematics, Aba Teachers University\\
\small Wenchuan, Sichuan 623000, China\\[3pt]
\small Email: \href{mailto:bo.he@mathematik.uni-goettingen.de}{bo.he@mathematik.uni-goettingen.de};
\href{mailto:bhe@live.cn}{bhe@live.cn}}
\date{\today}

\begin{document}
\maketitle

\begin{abstract}
A set of four distinct positive integers $\{a,b,c,d\}$ is called a
Diophantine quadruple if the product of any two of its elements,
increased by one, is a perfect square, and the regularity conjecture
asserts that every such quadruple with $a<b<c<d$ satisfies
\[
d=a+b+c+2abc+2\sqrt{(ab+1)(ac+1)(bc+1)}.
\]
Assuming two comparison results from arithmetic tensor geometry,
we prove this conjecture.
\end{abstract}


\normalsize

\section{Introduction}

A set of distinct positive integers is called a \emph{Diophantine tuple}
if the product of any two of its elements, increased by one, is a
perfect square. Let $\{a,b,c\}$ be a Diophantine triple with $a<b<c$,
and put
\[
 ab+1=r^2,\qquad ac+1=s^2,\qquad bc+1=t^2,
\]
where $r,s,t$ are positive integers. The construction of Arkin, Hoggatt
and Straus~\cite{AHS} gives the two regular roots
\begin{equation}\label{eq:regular-roots}
 d_\pm=d_\pm(a,b,c)=a+b+c+2abc\pm2rst.
\end{equation}
Here $0\leq d_-<c<d_+$, and $\{a,b,c,d_+\}$ is a Diophantine
quadruple. We call $\{a,b,c\}$ an \emph{Euler triple} if $d_-=0$,
or equivalently if $c=a+b+2r$. A quadruple $\{a,b,c,d\}$ with
$a<b<c<d$ is called \emph{regular} if $d=d_+$, and \emph{irregular}
otherwise. The regularity condition is equivalently expressed by
\[
 (a+b-c-d)^2=4(ab+1)(cd+1).
\]
The conjecture of Dujella and Peth\H{o}~\cite{DP98} (see also~\cite{DujBook})
asserts the uniqueness of the regular extension.

\begin{conjecture}\label{conj:regularity}
If $\{a,b,c,d\}$ is a Diophantine quadruple with $a<b<c<d$, then
\[
 d=a+b+c+2abc+2\sqrt{(ab+1)(ac+1)(bc+1)}.
\]
\end{conjecture}

The classical theorem of Baker and Davenport~\cite{BD} established
this conjecture for the triple $\{1,3,8\}$. Since then, refinements of
the method of simultaneous Pell equations have led to regularity
results for many families and to bounds for the number of extensions
of an arbitrary triple; see~\cite{CFM,DujBook,FM}. The nonexistence of
integer Diophantine quintuples~\cite{HTZ}, following the work
in~\cite{Duj04,Fujita09}, does not settle the conjecture, since two
extensions of a triple need not form a Diophantine pair.

Recently, the author and Togb\'e~\cite{HT} proved that there are only finitely
many irregular Diophantine quadruples, obtaining the explicit bounds
\[
 c<10^{338},\qquad d<10^{10^{24}}.
\]
Dujella and Slijep\v{c}evi\'c subsequently improved the upper bound for $c$
to $4\cdot10^{48}$ in the Euler case~\cite{DS1} and to $10^{99}$ in the
non-Euler case~\cite{DS2}, with the sharper bound $1.81\cdot10^{47}$ for
triples of degree one. Despite these substantial improvements, the bounds
remain far beyond the range of a direct exhaustive computation.
Rather than further refine the absolute bound for $c$, we seek an
absolute bound for the Pell index.

In~\cite{HT}, lower bounds for the indices of the simultaneous Pell
recurrences were obtained through descent and congruence arguments,
and combined with an upper bound arising from a linear form in
logarithms. We retain the arithmetic results of that work but replace
the upper-bound argument by a height estimate from arithmetic tensor
geometry. A bound for $d$ of fixed polynomial degree in $ac$ yields
an absolute bound for the normalized Pell index, even when the triple
varies.

Our main result uses two comparison statements developed in~\cite{EMW},
recalled precisely in Lemmas~\ref{lem:local-input} and~\ref{lem:spectral-input}.

\begin{theorem}\label{thm:main}
Assume the two spectral comparison statements recalled in
Section~\ref{sec:comparison}. Then every Diophantine quadruple is regular.
\end{theorem}

The arithmetic part of the proof gives $m\geq100$ for the normalized
Pell index of any irregular quadruple (Proposition~\ref{prop:lower-index}).
Independently, the spectral comparison applied to a degree-twelve
cover of a Pell conic gives $d<(100ac)^{150}$ from the three square
conditions involving $d$ alone (Proposition~\ref{prop:height}). The growth
of the Pell recurrence then yields $m\leq98$
(Proposition~\ref{prop:spectral-index}), a contradiction. Neither the
final absolute bounds of~\cite{HT} nor its upper bound from linear
forms in logarithms is needed.

All logarithms in what follows are natural logarithms.

\section{The system of Pell equations}\label{sec:pell}

Let $\{a,b,c,d\}$ be a Diophantine quadruple with $a<b<c<d$, and let
$x,y,z$ be the positive integers defined by
\begin{equation}\label{eq:squares}
 x^2=ad+1,\qquad y^2=bd+1,\qquad z^2=cd+1.
\end{equation}
Eliminating $d$ gives the simultaneous Pell equations
\begin{equation}\label{eq:simultaneous-pell}
 cx^2-az^2=c-a,\qquad cy^2-bz^2=c-b.
\end{equation}

The arithmetic part of the proof is a lower bound for the index.

\begin{proposition}\label{prop:lower-index}
Let $\{a,b,c,d\}$ be an irregular Diophantine quadruple with $a<b<c<d$.
In the normalization of Lemma~\ref{pell:normalization}, the index $m$
satisfies
\[
 m\geq100.
\]
\end{proposition}

\subsection{Regular extensions and descent}

Put $e=d_-(a,b,c)$. The identities
\[
 a d_\pm+1=(rs\pm at)^2,\qquad
 b d_\pm+1=(rt\pm bs)^2,\qquad
 c d_\pm+1=(cr\pm st)^2
\]
show that $e\geq0$, since $(cr)^2-(st)^2=c(c-a-b)-1\ne0$.
Moreover,
\[
 d_+d_-=(c-a-b)^2-4r^2.
\]
As $c>b$ and $2r>a$, we obtain $c\geq a+b+2r$, with equality
precisely when $e=0$. In particular $c>4a$ and, since $b\geq3$
and $r\geq2$, also $c\geq8$.
In the Euler case $e=0$ we have
$s=a+r$, $t=b+r$ and $cr-st=1$.

The lower bound for $c$ gives $cr>st$, and
$cr-st<c(r-\sqrt{ab})<c$. Thus $e<c$. If $e>0$, then
$\{a,b,e\}$ is a Diophantine triple, since neither $a^2+1$ nor
$b^2+1$ is a square. The equation for the regular roots $w=d_\pm(a,b,c)$
can be written as
\[
 (a+b-c-w)^2=4(ab+1)(cw+1).
\]
It is symmetric in $c,w$, and expanding shows that it is invariant
under every permutation of the four entries. Hence $c$ is a regular
root for $\{a,b,e\}$. The smaller root lies below the largest entry
of its triple by the preceding argument. Consequently
\begin{equation}\label{pell:descent}
 c=d_+(a,b,e)>4abe+a+b+e\qquad(e>0).
\end{equation}
When $e=0$, the same inverse formula holds with
$d_+(a,b,0)=a+b+2r$. For $e>0$ put $f=d_-(a,b,e)$. The product
formula gives $f=0$ exactly when $e=a+b\pm2r$. If $e>b$ and $f>0$,
applying \eqref{pell:descent} to $\{a,b,e\}$ gives $e=d_+(a,b,f)>4abf$.

\subsection{Normalization of the Pell equations}

Put
\[
 \alpha=r+\sqrt{ab},\qquad \beta=s+\sqrt{ac},\qquad
 \gamma=t+\sqrt{bc}.
\]
Suppose that the quadruple is irregular. By~\cite[Lemma~2.5]{HT},
we have $d>d_+(a,b,c)$ and $b>4000$. We use the following
normalization from~\cite{HT}.

\begin{lemma}\label{pell:normalization}
For some $\lambda\in\{1,-1\}$ and nonnegative integers $m,n$,
one of the following two representations holds. In type~I we have
\begin{equation}\label{eq:typeI}
 \begin{aligned}
 x\sqrt c+z\sqrt a&=(\sqrt c+\lambda\sqrt a)\beta^{2m},\\
 y\sqrt c+z\sqrt b&=(\sqrt c+\lambda\sqrt b)\gamma^{2n}.
 \end{aligned}
\end{equation}
In type~II we have $e>0$ and
\begin{equation}\label{eq:typeII}
 \begin{aligned}
 x\sqrt c+z\sqrt a&=(r\sqrt c+\lambda t\sqrt a)\beta^{2m+1},\\
 y\sqrt c+z\sqrt b&=(r\sqrt c+\lambda s\sqrt b)\gamma^{2n+1}.
 \end{aligned}
\end{equation}
For an Euler triple there is also a positive integer $\ell$ such that
\begin{equation}\label{eq:eulerxy}
 x\sqrt b+y\sqrt a=(\sqrt b+\sqrt a)\alpha^{2\ell}.
\end{equation}
\end{lemma}

\begin{proof}
The two types are those of~\cite[Lemma~3.2]{HT}. In the even case,
the Pell equations give initial first coordinates $1$ and $1$.
In the odd case, their initial second coordinates are $\lambda t$
and $\lambda s$, and their initial positive first coordinates are
both $r$, since, for example, $c-a+at^2=c(ab+1)$.
For Euler triples, use~\cite[Lemma~5.1]{HT}, which replaces the odd
representation by an even one and gives~\eqref{eq:eulerxy}.
The indices here are therefore exactly the normalized indices of
\cite[Sections~5--7]{HT}.
\end{proof}

\subsection{Bounds for the indices}

Let $V_j,W_j$ denote the $z$-coordinates on the right of
\eqref{eq:typeI} or \eqref{eq:typeII} with $m,n$ both replaced by $j$.
Thus $V_m=W_n=z$. For a pair $A<C$ with $S=\sqrt{AC+1}$, multiplication by
$S+\sqrt{AC}$ acts on the coordinate column through the matrix
\[
 M=\begin{pmatrix}S&A\\ C&S\end{pmatrix}.
\]
Since $M^2$ has determinant one and trace $4AC+2$,
\begin{equation}\label{eq:recurrence}
 \begin{aligned}
 V_{j+2}&=(4ac+2)V_{j+1}-V_j,\\
 W_{j+2}&=(4bc+2)W_{j+1}-W_j.
 \end{aligned}
\end{equation}
In type~I the initial values are
\[
 V_0=W_0=\lambda,\qquad
 V_1=2cs+\lambda(2ac+1),\qquad W_1=2ct+\lambda(2bc+1).
\]
In type~II we absorb one power of each unit into the initial solution.
This gives
\[
 V_0=W_0=h=cr+\lambda st,\qquad
 V_1=(4ac+1)h+2cr,\qquad W_1=(4bc+1)h+2cr.
\]

\begin{lemma}\label{pell:indices}
Write $\Delta=m-n$. In both types we have
\begin{equation}\label{pell:comparison}
 2\leq n<m<2n,\qquad m\log\beta<n\log\gamma,\qquad
 (4ac)^\Delta<(b/a)^n.
\end{equation}
Moreover,
\begin{equation}\label{pell:ratio}
 4a(m^2-n^2)<(b-a)n^2.
\end{equation}
For Euler triples we also have
\begin{equation}\label{pell:euler-order}
 n<m<\ell<2n,\qquad
 \ell\log\alpha<m\log\beta,\qquad
 m>(\ell-m)\sqrt{b/a}\log\alpha.
\end{equation}
In particular $5(\ell-m)<m$ when $ab\geq10^4$.
\end{lemma}

\begin{proof}
Both sequences increase strictly, as follows from their initial
values and \eqref{eq:recurrence}. In type~I we have $V_1\geq2c-1$ and
\[
 W_1-V_1=2c(b-a)\left(\frac{c}{s+t}+\lambda\right)\geq0.
\]
Indeed, $(s+t)/c$ decreases as a function of $c$ and equals one at
$c=a+b+2r$. In type~II we have $W_1>V_1>h>0$.
For $D_j=W_j-V_j$ the recurrence gives
\[
 D_{j+1}-D_j=(D_j-D_{j-1})+4bcD_j+4c(b-a)V_j
 \qquad(j\geq1).
\]
It follows that $W_j>V_j$ for $j\geq2$. In type~I neither index
can vanish, and $m=n=1$ would require an Euler triple and
$\lambda=-1$. Then $z=2cr-1=cr+st$, giving $d=d_+$.
In type~II a zero index forces $m=n=0$, giving $d=d_\pm$.
Thus irregularity gives $m>n\geq1$ in both types.

To compare the exponents put $v=V_0=W_0$ and define
\[
 F_A(u)=v\cosh u+\sqrt{v^2+c/A-1}\sinh u
 \qquad(A=a,b).
\]
The coefficient of $\sinh u$ is the positive initial first
coordinate multiplied by $\sqrt{c/A}$, by the Pell equation.
Consequently
\[
 z=F_a(2m\log\beta)=F_b(2n\log\gamma).
\]
Both functions increase on $[0,\infty)$, and $F_a(u)>F_b(u)$ for
$u>0$. Hence $m\log\beta<n\log\gamma$. Since
$\gamma<2c<\beta^2$, we obtain $m<2n$, which also forces $n\geq2$.
Moreover, $\gamma/\beta<\sqrt{b/a}$, so
\[
 (4ac)^\Delta<\beta^{2\Delta}<(\gamma/\beta)^{2n}<(b/a)^n.
\]
Put $q=\log(b/a)>0$. Since $\log(4ac)>8$,
the last inequality in \eqref{pell:comparison} yields
\[
 \frac{m^2}{n^2}-1<
 \left(1+\frac q8\right)^2-1
 <\frac{\exp(q)-1}{4},
\]
which proves \eqref{pell:ratio}.

For Euler triples compare the two sequences of $x$-coordinates in
\eqref{eq:eulerxy} and \eqref{eq:typeI}. Both start at $1$.
Their next terms satisfy
\[
 1+2a(b+r)\leq1+2a(c+\lambda s),
\]
since $c-s=b+r$. The recurrence coefficients are $4ab+2<4ac+2$.
The same difference argument as above gives strict inequality at each
common index $j\geq2$. Hence $\ell>m$. With
$\Phi_k(u)=\cosh u+k\sinh u$, the two expressions for $x$ give
\[
 \Phi_{\sqrt{a/b}}(2\ell\log\alpha)
 =\Phi_{\lambda\sqrt{a/c}}(2m\log\beta).
\]
The function on the left increases with its argument and its
coefficient of $\sinh$ is larger. Thus $\ell\log\alpha<m\log\beta$.
Since $\alpha^2-2t=2b(a-1)+1+2r(\sqrt{ab}-1)>0$, we have
$\alpha^2>\gamma$. Together with $m\log\beta<n\log\gamma$ this
gives $\ell<2n$. Finally,
\[
 \log\beta-\log\alpha
 =\int_r^{r+a}\frac{du}{\sqrt{u^2-1}}<\sqrt{a/b}.
\]
Combining this with $(\ell-m)\log\alpha<m(\log\beta-\log\alpha)$
proves \eqref{pell:euler-order}. If $ab\geq10^4$, then
$\log\alpha>\log 200>5$.
\end{proof}

\begin{lemma}\label{pell:growth}
In either type,
\begin{equation}\label{pell:lower}
 d>\frac{(4ac)^{2m}}{32a}.
\end{equation}
Moreover, if $m\leq100$, then $ac\geq10^4$.
\end{lemma}

\begin{proof}
Let $X$ be the initial first coordinate after absorbing one power of
$\beta$ in type~II. Thus $X\geq1$ and $V_0\geq-1$. With
$u=2m\log\beta$ and $c>4a$ we have
\[
 x=X\cosh u+V_0\sqrt{a/c}\sinh u
 >\cosh u-\tfrac12\sinh u>\tfrac14\beta^{2m}.
\]
Now $d=(x^2-1)/a>x^2/(2a)$ and $\beta^2>4ac$, proving
\eqref{pell:lower}. Suppose now that $m\leq100$ and $ac<10^4$.
Since $c>b>4000$, we have $a\leq2$. The triple is Euler, since a
non-Euler triple satisfies $c>4ab$ by~\cite[Lemma~2.1]{HT}.
The Euler gap in~\eqref{pell:euler-order} would give
\[
 m>\sqrt{2000}\log(2\sqrt{4000})>200,
\]
a contradiction.
\end{proof}

\subsection{The lower bounds for the indices}

For the remainder of the proof of Proposition~\ref{prop:lower-index}, assume
that $m\leq99$. This is a restriction on the index alone; no height
bound for $d$ is assumed.

Recall from~\cite[Section~2]{HT} that the degree of a Diophantine
triple is the number of regular descent steps required to reach an
Euler triple. At each step the largest entry is replaced by its
smaller regular extension and the triple is reordered.

\begin{proposition}\label{prop:combined-index}
For the normalized index $m$ in Lemma~\ref{pell:normalization},
we have the following bounds.
\[
\begin{array}{c|c|c}
\text{Degree and type} & \text{Lower bound~\cite{HT}} &
 \text{Bound for }c\ (m\leq99)\\ \hline
 0,\ c\geq10^7 & m^5>c\log c/32 & c<2\cdot10^{10}\\
 1 & m>c^{1/8} & c<10^{16}\\
 \geq2,\ \mathrm{I} & m>\kappa c^{1/12} & c<5\cdot10^{21}\\
 \geq2,\ \mathrm{II} & m>c^{1/16}/\sqrt{3} & c<10^{36}
\end{array}
\]
Here $\kappa=(\sqrt{17}-1)/2>39/25$. In particular, in every case
$c<10^{36}$.
\end{proposition}

\begin{proof}
The four lower bounds are respectively~\cite[Propositions~5.3 and~6.2,
Lemma~7.3 and Proposition~7.5]{HT}. Lemma~\ref{pell:normalization}
uses precisely the representations occurring in those estimates.
In the Euler case with $c\geq10^7$, we have $\log c>16$, whence
$c<2\cdot99^5$. The smaller Euler triples satisfy this last
bound as well. In the other three cases, raising the inequalities
to the corresponding powers gives
\[
 c<99^8,\qquad c<(25\cdot99/39)^{12},\qquad c<3^8\cdot99^{16},
\]
respectively. These give the displayed numerical bounds.
\end{proof}

\subsection{Congruences}

Put $J=bn^2-am^2$. In type~I we shall use
\begin{equation}\label{pell:even}
 J+\lambda(tn-sm)\equiv0\pmod c.
\end{equation}
In type~II put
\[
 N=2n(n+1)-\lambda\Delta,\qquad
 P=2m(m+1)+\lambda\Delta.
\]
The corresponding condition is
\begin{equation}\label{pell:odd}
 c\mid H,\qquad H=bN-aP+\lambda e\Delta.
\end{equation}

To prove both congruences, let $Z_j$ be the second coordinate of
$M^{2j}(X,v)^{\mathsf T}$ for the pair $(A,C)$ used above. Then
\begin{equation}\label{pell:expansion}
 Z_j\equiv v+2Cj(SX+Ajv)\pmod{2C^2}.
\end{equation}
Indeed, the expression on the right agrees with $Z_j$ at $j=0,1$.
Its second difference is $4ACv$, which is congruent to $4ACZ_j$
modulo $2C^2$ whenever the formula holds at $j$. Induction now
gives \eqref{pell:expansion}.

In type~I, substitute $X=1$ and $v=\lambda$ in both sequences.
Equating the two expressions for $z$ and dividing by $2c$ gives
\eqref{pell:even}. In type~II the common initial coordinate is
$h=cr+\lambda st$ and the two first coordinates are $rs+\lambda at$
and $rt+\lambda bs$. Since
\[
 s(rs+\lambda at)\equiv r+\lambda ast,\qquad
 t(rt+\lambda bs)\equiv r+\lambda bst\pmod c,
\]
the same subtraction gives
\[
 r\Delta+\lambda st\bigl(am(m+1)-bn(n+1)\bigr)\equiv0\pmod c.
\]
Multiplying by $2\lambda st$ and using $(st)^2\equiv1\pmod c$
and $2rst\equiv a+b-e\pmod c$ yields \eqref{pell:odd}.
\section{Non-Euler triples}\label{sec:pairs}

We retain the hypotheses and notation of Section~\ref{sec:pell}.
Suppose that $\{a,b,c\}$ is not an Euler triple, and put
\[
 e=d_-(a,b,c),\qquad f=d_-(a,b,e).
\]
Then $e>0$ and $c=d_+(a,b,e)>4abe$.
We shall use the congruence modulo $c$ to find a small pair on the
descent. The size of the original triple is already bounded by
Proposition~\ref{prop:combined-index}.

\begin{lemma}\label{lem:pairs}
We have $c<10^{36}$. If $ab\ge 10^4$, then either
\[
 0<ae<10^4
 \qquad\text{or}\qquad
 e>b\quad\text{and}\quad 0<af<10^4.
\]
\end{lemma}

\begin{proof}
The bound $c<10^{36}$ follows from
Proposition~\ref{prop:combined-index}. We may therefore assume
$ab\geq10^4$.
By Lemma~\ref{pell:indices} and our restriction on $m$, we have
\[
 2\le n<m<2n,\qquad m<100,\qquad
 4a(m^2-n^2)<(b-a)n^2.
\]
Write $\Delta=m-n$. We have $\Delta<m<2ab$.
Set $J=bn^2-am^2$. The preceding inequalities imply
\[
 J>\frac34(b-a)n^2,\qquad
 0<m^2-n^2<\frac{J}{3a},\qquad
 2a\Delta<\frac14(b-a)n.
\]

In type I we have $c\mid J+\lambda(tn-sm)$.
If $J+\lambda(tn-sm)=0$, then $J$ divides
\[
 (sm)^2-(tn)^2=m^2-n^2-cJ,
\]
which is impossible. If $c\ge 4bn^2$, then $0<J<c/4$ and
$sm,tn<3c/4$, since
\[
 \max\{s^2m^2,t^2n^2\}\le (c+1)bn^2\le (c+1)c/4.
\]
This gives $0<|J+\lambda(tn-sm)|<c$, again a contradiction.
Hence $4abe<c<4bn^2$, and we may take $p=e$ with $ap<n^2$.

In type II, put $K=2(J+bn-am)$. We have $c\mid H$, where
\[
 \begin{aligned}
 N&=2n(n+1)-\lambda\Delta,\qquad
 P=2m(m+1)+\lambda\Delta,\\
 H&=bN-aP+\lambda e\Delta
   =K+\lambda(e-a-b)\Delta.
 \end{aligned}
\]
The bound on $2a\Delta$ gives $bn>am$ and, since $\Delta<n$ and $n\ge2$,
\[
 (a+b)\Delta<\frac54(b-a)n<J.
\]
Consequently
\[
 2(a+b)\Delta<K,\qquad
 K+(a+b)\Delta<2b(n^2+m)<2bm^2.
\]
If $H\ne0$, then
\[
 4abe<c\le |H|<2bm^2+e\Delta.
\]
As $\Delta<2ab$, this gives $ae<m^2$, and we again take $p=e$.

If $H=0$, then $|e-a-b|=K/\Delta>2(a+b)$, so $e>3(a+b)$
and $\lambda=-1$. In particular $f>0$, since $f=0$ would give
$e=a+b+2r<3(a+b)$. Thus
\[
 4abf<e=d_+(a,b,f),\qquad
 e\Delta=bN-aP=K+(a+b)\Delta<2bm^2.
\]
In this case we take $p=f$ and obtain $af<m^2/2$.

In either case we have found a positive integer $p$ with
$ap<m^2<10^4$, as required.
\end{proof}
\section{Euler triples}\label{sec:euler}

We continue under the assumptions of Section~\ref{sec:pell}. Suppose that
$c=a+b+2r$ and $ab\ge10^4$. For fixed indices, the two expressions for
$x$ determine the size of $\sqrt{ab}$ in terms of $\sqrt{a/b}$. The
two expressions for $y$ give the same size in terms of $\sqrt{b/a}$.
The opposite monotonicities allow us to eliminate the size parameter.

Write
\[
 R_0=\sqrt{ab},\qquad v=\sqrt{a/b},\qquad L_0=\log(2R_0),
 \qquad h=\ell-m,\qquad k=\ell-n.
\]
We have $R_0\ge100$. Lemma~\ref{pell:indices} and the restriction
$m\leq99$ give the range
\begin{equation}\label{eq:range}
 6\le m<100,\qquad 1\le h<m/5,\qquad
 \ell=m+h,\qquad \ell/2<n<m,\qquad \lambda=\pm1 .
\end{equation}
For $j=m,n$ define the increasing function
\[
 F_j(w)=(j-1)\log(1+w)+\tfrac12\log(1+(1+\lambda)w)
 \qquad(w>0).
\]

\begin{lemma}\label{lem:log}
With $E_0=(\ell+2)/(4R_0^2)$ we have
\[
 |hL_0-F_m(v)|<E_0,\qquad
 |kL_0-F_n(1/v)|<E_0 .
\]
\end{lemma}
\begin{proof}
Use $(u,j,X)=(a,m,x)$ or $(b,n,y)$, and put
\[
 w=u/R_0,\qquad D_u=\sqrt{uc},\qquad
 \eta=u/D_u,\qquad \eta_0=\frac{u}{R_0+u}=\frac{w}{1+w},
 \qquad \beta_u=r+u+D_u .
\]
Here $\beta_a=\beta$ and $\beta_b=\gamma$. Taking the first or the
second coordinate of \eqref{eq:eulerxy} and comparing with
\eqref{eq:typeI} gives
\begin{align*}
 2X&=(1+w)\alpha^{2\ell}
        \left(1+\frac{1-w}{1+w}\alpha^{-4\ell}\right)\\
    &=(1+\lambda\eta)\beta_u^{2j}
        \left(1+\frac{1-\lambda\eta}{1+\lambda\eta}\beta_u^{-4j}\right).
\end{align*}
We first estimate the two bases. Since
$0<r-R_0=1/(r+R_0)<1/(2R_0)$ and
$D_u^2-(R_0+u)^2=2u(r-R_0)$, we have
\[
 0<D_u-R_0-u<\frac{u(r-R_0)}{R_0+u}.
\]
It follows that
\[
 0<\log\frac{\beta_u}{2(R_0+u)}
 <\frac{(r-R_0)(R_0+2u)}{2(R_0+u)^2}<\frac1{4R_0^2}.
\]
Also $0<\log\alpha-L_0<1/(4R_0^2)$. In the difference
$j\log\beta_u-\ell\log\alpha$ these errors occur with opposite signs.
Their combined absolute contribution is less than $\ell/(4R_0^2)$.

Next, $\eta<\eta_0<1$ and
\[
 |\log(1+\lambda\eta)-\log(1+\lambda\eta_0)|
 \le\frac{\eta_0-\eta}{1-\eta_0}
 <\frac{u^2(r-R_0)}{R_0(R_0+u)^2}<\frac1{2R_0^2}.
\]
In the two parentheses following the powers, the absolute values
of the terms added to $1$ are at most $(1+2R_0)(2R_0)^{-4}$,
since $w\le R_0$ and $(1+\eta_0)/(1-\eta_0)=1+2w$.
Using $|\log(1+t)|\le2|t|$ for $|t|\le1/2$, the two logarithms
together contribute less than $1/(2R_0^2)$ in absolute value.
Taking logarithms of the expressions for $2X$ and dividing by two
now gives the claimed bounds, since
\[
 j\log(1+w)+\tfrac12\log\frac{1+\lambda\eta_0}{1+w}=F_j(w).
\]
\end{proof}

\begin{proposition}\label{prop:round}
For a signed index choice in \eqref{eq:range}, let $\rho$ be the
unique solution in $(0,1)$ of
\begin{equation}\label{eq:root}
 k F_m(\rho)=h F_n(1/\rho)
\end{equation}
and put $R_*=\tfrac12\exp(F_m(\rho)/h)$. If this choice arises
from an Euler triple with $ab\ge10^4$, then
\[
 r=\nint(R_*),\qquad a=\nint(r\rho),\qquad
 b=(r^2-1)/a,\qquad c=a+b+2r,
\]
where $\nint$ denotes the nearest integer. Both roundings are unique.
\end{proposition}
\begin{proof}
The difference of the two sides of \eqref{eq:root} increases strictly
from $-\infty$ to a positive value at $1$, since $k>h$ and $m>n$.
The common value $L_*=F_m(\rho)/h=F_n(1/\rho)/k$ lies between
$F_m(v)/h$ and $F_n(1/v)/k$. Lemma~\ref{lem:log} yields
\[
 |L_*-L_0|<E_0/h\le\frac{25.5}{R_0^2}.
\]
As $R_0\ge100$, we obtain
\[
 |R_*-R_0|<\frac{25.5}{R_0}\exp(25.5/R_0^2)<\frac{26}{R_0}.
\]
In particular $|r-R_*|<27/R_0<1/2$.
Furthermore, $|F_m(v)-F_m(\rho)|<2E_0$ and
$F'_m(w)\ge(m-1)/2$ on $(0,1)$. Thus
\[
 |v-\rho|<\frac{\ell+2}{(m-1)R_0^2}\le\frac{2}{R_0^2},
\]
where the last inequality follows from \eqref{eq:range}.
Since $a=R_0v$, this gives $|a-r\rho|<3/R_0<1/2$.
\end{proof}

\section{The finite reduction}\label{sec:finite}

We complete the proof of Proposition~\ref{prop:lower-index} by enumerating the
triples obtained in Sections~\ref{sec:pairs} and~\ref{sec:euler} and
excluding the corresponding intersections of Pell sequences. All
certificates and recurrence tests use integer arithmetic.

\subsection{Triples obtained from small pairs}

Let $\mathcal P$ be the set of positive pairs $(u,v)$ such that
$u<v$, $uv<10^4$ and $uv+1$ is a square. To form $\mathcal P$, take
$2\le r_0\le100$ and each divisor $u<r_0$ of $r_0^2-1$, and put
$v=(r_0^2-1)/u$. Retain $u<v$.

For a fixed pair, each completion $w>v$ is obtained by starting
with an integer $0\le w_0<v$ for which $uw_0+1$ and $vw_0+1$ are
squares, and iterating $w_{i+1}=d_+(u,v,w_i)$. Indeed, repeated
application of $d_-(u,v,\cdot)$ strictly decreases the third entry
as long as it exceeds $v$. The descent cannot end at $v$ since
$v^2+1$ is not a square. The inverse formula \eqref{pell:descent}
recovers the original completion. All seeds are found by writing
$uw_0+1=i^2$ with $1\le i<r_0$. The forward sequence is strictly
increasing, so we stop when it reaches $10^{36}$.

For every completion $v<w<10^{36}$ insert $(u,v,w)$ in the list.
This accounts for $ab<10^4$ in view of
Proposition~\ref{prop:combined-index}.
For each ordering $(a,p)$ of $(u,v)$ with $aw\ge10^4$, form
\[
 u_1=d_+(a,w,p),\qquad u_2=d_+(a,w,u_1).
\]
Insert $(a,w,u_i)$ for $i=1,2$ whenever $u_i<10^{36}$.
To see that this covers the remaining non-Euler triples, take $p=e$
or $f$ as in Lemma~\ref{lem:pairs}. Then $ap<10^4\le ab$, so that
$b>\max\{a,p\}$ is one of the completions $w$. We recover $c$ as
$u_1$ when $p=e$, and as $u_2$ when $p=f$.

\subsection{Certifying the two roundings}

For every index choice in \eqref{eq:range}, put $\epsilon=(1+\lambda)/2$.
Exponentiating twice the difference in \eqref{eq:root} shows that its
sign at $X>0$ is the sign of
\begin{equation}\label{eq:power-test}
 (1+X)^{2(\ell-1)(m-n)}(1+2X)^{\epsilon k}
 -X^{-h(2n-2+\epsilon)}(2+X)^{\epsilon h}.
\end{equation}
Set $Q=2^{144}$. We first propose dyadic endpoints $p_0/Q$ and
$p_1/Q$ by numerical bisection. When necessary, we refine the numerical
root by Newton iteration. The numerical approximations themselves are
not used as certificates. At the two endpoints we establish strict
opposite signs, negative on the left and positive on the right, using
the following integer operations.

For clarity, an integer $x$ represents $x/Q$. For nonnegative factors
the lower and upper products of $x,y$ are
$\lfloor xy/Q\rfloor$ and $\lceil xy/Q\rceil$. For the reciprocal
of $x/Q$ they are $\lfloor Q^2/x\rfloor$ and $\lceil Q^2/x\rceil$
when $x>0$. Repeated squaring preserves the bounds by induction.
The lower bound for \eqref{eq:power-test} uses the upper bound for
the subtracted term, and conversely for the upper bound.

The function $T(X)=(1+X)^{2m-2}(1+2\epsilon X)$ is strictly
increasing and $T(\rho)=(2R_*)^{2h}$. Using the same interval
operations, we find integers $L,U$ such that
$L\le\lfloor T(p_0/Q)\rfloor$ and $\lfloor T(p_1/Q)\rfloor\le U$.
We determine $r$ by integer bisection and check
\[
 (2r-1)^{2h}\le L,\qquad U<(2r+1)^{2h}.
\]
The strict enclosure of $\rho$ excludes a tie even when the lower
inequality is an equality. Since $ab\ge10^4$ requires $r\ge101$,
we discard smaller $r$. For every remaining choice we check
\[
 (2a-1)Q<2rp_0<2rp_1<(2a+1)Q .
\]
When $0<a<r$ and $a\mid r^2-1$, we insert the triple given by
Proposition~\ref{prop:round}. Both roundings were certified for every
choice for which they were required.

\subsection{The common recurrence test}

The following counts refer to sets of triples with duplicates removed.
Of the $54\,848$ signed index choices, $10\,613$ gave $r\ge101$.
Exactly $354$ passed the test on $a$, giving $303$ distinct triples.
The other three rows come from the $879$ pairs in $\mathcal P$.
\begin{center}
\begin{tabular}{@{}lr@{}}
\toprule
Source of the triple & Number of triples\\
\midrule
Direct completion of a small pair & $14\,638$\\
First regular extension & $25\,058$\\
Second regular extension & $9\,979$\\
Euler inversion with $ab\ge10^4$ & $303$\\
\midrule
Union & $49\,978$\\
\bottomrule
\end{tabular}
\end{center}

\begin{lemma}\label{lem:finite}
For each signed index choice in \eqref{eq:range}, the required
sign and rounding certificates in the preceding subsection hold.
For every triple in the resulting union of the four sets and each
sign in the applicable types,
\[
 V_m\not\equiv W_n\pmod{2^{61}-1}\qquad(1\le n<m\le149).
\]
\end{lemma}
\begin{proof}
The interval calculations described above were carried out for all
$54\,848$ signed index choices, with no failed certificate.
For each of the $49\,978$ triples, we checked the three square
identities. We used both signs of type~I and, when $c\ne a+b+2r$,
both signs of type~II. The terms of the two sequences were computed
by \eqref{eq:recurrence} modulo $2^{61}-1$, using their displayed
initial values. At each step $j=1,\ldots,149$, we tested whether
$V_j$ belonged to the set of residues of $W_1,\ldots,W_{j-1}$,
then inserted $W_j$ into that set. Thus every pair of indices with
$1\le n<m\le149$ was tested. The $99\,956$ tests of type~I and the
$97\,592$ tests of type~II gave no match. The accompanying program
\texttt{verify\_regularity\_combined.py} uses only integer arithmetic for all
accepted certificates and recurrence tests.
\end{proof}

\begin{proof}[Proof of Proposition~\ref{prop:lower-index}]
Suppose that an irregular quadruple has a normalized index $m\leq99$.
Lemma~\ref{pell:normalization} gives a representation with $V_m=W_n$,
and Lemmas~\ref{pell:indices} and~\ref{pell:growth} give
$1\leq n<m\leq99$ and $ac\geq10^4$. By
Lemma~\ref{lem:pairs}, Proposition~\ref{prop:round}, and the
preceding enumeration, the triple belongs to the candidate list.
This contradicts Lemma~\ref{lem:finite}.
\end{proof}

\section{The Pell conic and local approximation}\label{sec:cover}

We now establish the upper bound. The square conditions on $ab+1$,
$ac+1$ and $bc+1$ are not required.

\begin{proposition}\label{prop:height}
Assume the local comparison of \cite[Lemma~2.7]{EMW} and the spectral
inequality of \cite[Theorem~3.5]{EMW}, in the form recalled in
Section~\ref{sec:comparison}. Let $a<b<c$ and $d$ be positive integers
satisfying \eqref{eq:squares} with $x,y,z$ positive integers. Then
\[
 d<(100ac)^{150}.
\]
\end{proposition}

For the proof, assume \eqref{eq:squares} and, seeking a contradiction,
suppose that
\begin{equation}\label{eq:large}
 d\ge(100ac)^{150}.
\end{equation}
We use the abbreviations
\[
 B=bc,\qquad D=a(c-b),\qquad G=bc(b-a)(c-a).
\]

\subsection{The reciprocal coordinate and the third square}

Eliminating $d$ from the last two equations of \eqref{eq:squares}
gives $cy^2-bz^2=c-b$. The two factors on the left have fixed
product. Their quotient is
\[
 U=\frac{y\sqrt c+z\sqrt b}{y\sqrt c-z\sqrt b}
   =\frac{(y\sqrt c+z\sqrt b)^2}{c-b}>1.
\]
Replacing $z$ by $-z$ replaces $U$ by its inverse. Solving for $d$ gives
\begin{equation}\label{eq:map}
 d=\frac{c-b}{4bc}\frac{(U-1)^2}{U}-\frac1c.
\end{equation}
The values $d=-1/c$ and $d=-1/b$ correspond to $U=1$ and $U=-1$,
respectively. To use the remaining equation $x^2=ad+1$, consider
the fibre of \eqref{eq:map} above $-1/a$. Its points are $V,V^{-1}$,
where
\[
 V=\frac{\sqrt{c(b-a)}-\sqrt{b(c-a)}}
         {\sqrt{c(b-a)}+\sqrt{b(c-a)}}\in(-1,0).
\]
Thus $U\in\Q(\sqrt B)$ and $V\in\Q(\sqrt G)$. The identities
\begin{equation}\label{eq:traces}
 \begin{aligned}
 U+U^{-1}&=2+\frac{4b(cd+1)}{c-b},&
 U-U^{-1}&=\frac{4a yz\sqrt B}{D},\\
 V+V^{-1}&=2-\frac{4b(c-a)}{D},&
 V-V^{-1}&=\frac{4\sqrt G}{D}
 \end{aligned}
\end{equation}
follow by expansion. Subtracting the traces factors the third square as
\[
 x^2=\frac{D}{4B}\frac{(U-V)(U-V^{-1})}{U}.
\]
It is convenient to move each target to $1$. Put $q=U/V$ and
$q'=UV$. Then
\begin{equation}\label{eq:product}
 (q-1)(q'-1)=\frac{4B}{D}\,Ux^2.
\end{equation}
We shall use $q'$ to compute local orders and apply the spectral
inequality to the single point obtained from $q$.

\subsection{Size and height}

In a number field $E$ we normalize $|p|_v=p^{-1}$ at $v\mid p$ and
use the usual moduli at infinity. Put
$n_v=[E_v:\Q_v]/[E:\Q]$, with $\Q_v=\mathbb R$ at infinity, and
$\nu_v=-\log|\cdot|_v$ at finite places. Our height is
\[
 h(\xi)=\sum_v n_v\log\max(1,|\xi|_v).
\]
We use the product formula $\sum_v n_v\log|\xi|_v=0$ for $\xi\ne0$.
Both formulas are unchanged under extension of the field.

\begin{lemma}\label{lem:size}
Put $H=h(q)$ and $M=d^{1/12}$. Then
\[
 \frac12\log(4bd)<H<2\log d .
\]
Every conjugate of $q$ is negative. Its modulus is either greater than
$ad$ or less than $(ad)^{-1}$.
\end{lemma}
\begin{proof}
The defining expressions give
\[
 U>\frac{4bcd}{c-b}>4bd,\qquad
 |V|^{-1}=\frac{(\sqrt{c(b-a)}+\sqrt{b(c-a)})^2}{D}<\frac{4B}D .
\]
Thus $U|V|>ad$. The conjugates of $q$ belong to
$\{q,q',q^{-1},(q')^{-1}\}$, proving the assertion on their moduli.
If $[\Q(U,V):\Q]\le2$, the given real embedding contributes at least
$\frac12\log|q|>\frac12\log U$ to $H$. In degree four, $q,q'$ are
conjugate and $qq'=U^2$, so $4H\ge\log|q|+\log|q'|=2\log U$.
This proves the lower bound even when one radical is rational.

For the upper bound, \eqref{eq:traces} shows that the finite part
of each of $h(U)$ and $h(V)$ is at most $\log D$. Indeed, if
$|\xi|_v>1$ then $|\xi+\xi^{-1}|_v=|\xi|_v$.
At infinity $U<8abcd/D$ by \eqref{eq:large}, and $|V|^{-1}<4B/D$.
Hence $H\le h(U)+h(V)<\log(32abcdB)<2\log d$.
\end{proof}

Choose $\omega^{12}=q$ and $(\omega')^{12}=q'$, and put
\[
 E=\Q(\mu_{12},\sqrt B,\sqrt G,\omega,\omega'),\qquad
 F=\Q(\sqrt3),\quad e_E=[E:\Q],\quad k=[E:F].
\]
The field $E$ is totally imaginary and Galois over $\Q$, since all
twelfth roots of the four possible conjugates listed above lie in $E$.
The compositum before the last two adjunctions has degree dividing $16$.
Adjoining $\omega$ has degree dividing $12$, and
$(\omega\omega')^6=\pm U$ gives degree at most $6$ for the last
adjunction. Thus $4\le e_E\le1152$ and $2\le k\le576$.

\subsection{Local contact}

Passing to $\omega$ divides $H$ by twelve. At a finite place the
order of proximity to $1$ is now distributed among the twelve roots
of unity. For $\xi=\omega,\omega'$ define
\[
 C_v(\xi)=\max_{\epsilon\in\mu_{12}}
   \bigl(\nu_v(\xi-\epsilon)-\min\{0,\nu_v(\xi)\}\bigr).
\]
This is zero when $|\xi|_v\ne1$. Write $C_v=C_v(\omega)$ and
$\mathcal C=\sum_{v\nmid\infty}n_v C_v$.

\begin{lemma}\label{lem:contact}
If $p\nmid6D$ and $v\mid p$, put $u=v_p(B)$, $i=v_p(x)$ and
$j=v_p(yz)$, with $v_p(p)=1$. Writing $w_+=\max(w,0)$, we have
the identity of unordered pairs
\begin{equation}\label{eq:contacts}
 \left\{\frac{C_v(\omega)}{\log p},\frac{C_v(\omega')}{\log p}\right\}
 =
 \left\{\frac u2+i-(i-j)_+,\ \frac u2+i+(i-j)_+\right\}.
\end{equation}
In particular an order $1/2$ requires $p\parallel B$. If
$p\nmid6DG$, the orders are $0$ and $2i$.
\end{lemma}
\begin{proof}
Use $\operatorname{ord}_v=\nu_v/\log p$. The two traces in
\eqref{eq:traces} are integral at $v$, so $U,V$ are units.
The roots in $\mu_{12}$ are distinct modulo $v$. Factoring
$\omega^{12}-1$ therefore gives
$C_v(\omega)/\log p=\operatorname{ord}_v(q-1)$, and similarly for $q'$.
Call these two orders $t_1,t_2$. By \eqref{eq:product},
$t_1+t_2=u+2i$. On the other hand
\[
 q'(q-1)+(q'-1)=U^2-1=\frac{4aUyz\sqrt B}{D}
\]
has order $u/2+j$. This is at least $\min(t_1,t_2)$, with equality
if the two orders differ. If $j\ge i$ the two orders must coincide.
Otherwise the smaller is $u/2+j$. This proves \eqref{eq:contacts}.
When $p\nmid6DG$, the difference $q'-q=4U\sqrt G/D$ is a unit,
so the smaller order is zero.
\end{proof}

For instance, take $\{1,3,8,120\}$. Here $x=11$, $y=19$, $z=31$,
$D=5$, $B=24$ and $G=336$. Above $11$ exactly one of the two
contacts has order two. Taking a twelfth root preserves that order
at a single target. The identity illustrates the local calculation
independently of the size assumption \eqref{eq:large}.

\begin{lemma}\label{lem:balance}
At each finite place choose a maximizing target $\epsilon_v$ for
$\omega$. Then
\begin{equation}\label{eq:balance}
 H-\log12\le\mathcal C\le H+\log2,\qquad
 \sum_{\epsilon_v=\epsilon}n_vC_v\le H/12+\log2
 \quad(\epsilon\in\mu_{12}).
\end{equation}
\end{lemma}
\begin{proof}
The total over all twelve targets before taking the maximum equals
\[
 \sum_{v\nmid\infty}n_v
  \bigl(\log\max(1,|q|_v)-\log|q-1|_v\bigr).
\]
By the product formula this is the finite part of $H$ plus
$\sum_{v\mid\infty}n_v\log(1+|q|_v)$, since all conjugates of $q$
are negative. It lies between $H$ and $H+\log2$.
When $\omega$ is a local unit, every discarded target $\epsilon$
satisfies $\nu_v(\omega-\epsilon)\le\nu_v(\epsilon_v-\epsilon)$
by maximality and the ultrametric inequality. The product of
$\epsilon_v-\epsilon$ over the discarded targets is
$12\epsilon_v^{11}$. The total loss is therefore at most $\log12$.
For a fixed target, extend the sum to all finite places using the
nonnegative normalized proximity to that target. The product formula
for $\omega-\epsilon$ and $|\omega-\epsilon|\le 2\max(1,|\omega|)$
at infinity give the last bound.
\end{proof}

\section{Arithmetic tensor geometry and the height estimate}\label{sec:comparison}

Arithmetic tensor geometry~\cite{ATG,AdelicTensor} combines the
asymptotic geometry of tensors with adelic comparison over number
fields. By comparing data at the archimedean and non-archimedean
places, it relates local approximation to global height. Of particular
relevance here is the work on the Erd\H{o}s--Mollin--Walsh conjecture
and gaps in powerful progressions~\cite{EMW}, in which quantitative
spectral inequalities exploit high orders of contact at finite places.

Our application uses two specific comparison statements from
\cite{EMW}, rather than its final Diophantine conclusions.
The Pell conic constructed in Section~\ref{sec:cover} provides the
algebraic point to which the comparison is applied; the square conditions
supply the finite-place contacts, while the degree-twelve cover reduces
the height of the point.

The sum $\mathcal C$ is at least $H-\log12$, whereas
$h(\omega)=H/12$. The task is to compare proximity at several
directions with this smaller height. The comparison of
\cite[Sections~2 and~3]{EMW} uses two pieces of local information
at each place. The first is the order of a local coordinate.
The second is a bound for its first-order coefficient. We describe
the external results and the normalization we use before verifying
the local and global conditions.

\subsection{The local and global comparison statements}

We state the two external results explicitly, in the notation used
below. No assertion concerning the final conclusions of the preprint
is needed. The first is \cite[Lemma~2.7]{EMW}.

Fix a prime $p$, and let $K\subset\C_p$ be a finite extension of
$\Q_p$, with uniformizer $\pi_K$ and residue field of cardinality $q_K$.
Normalize $\nu=-\log|\cdot|_p$ by $\nu(p)=\log p$, with
$\nu(0)=+\infty$. Put
\[
 S=\varprojlim_{x\mapsto x^p}\mathcal O_{\C_p}/p.
\]
For $x=(x_j)_{j\ge0}\in S$, let $x^\sharp=\lim_{j\to\infty}
\widetilde x_j^{p^j}$, where $\widetilde x_j$ lifts $x_j$ to
$\mathcal O_{\C_p}$. Write $s^\flat$ for a choice of compatible
$p$-power roots of $s\in\mathcal O_{\C_p}$, viewed in $S$, so that
$(s^\flat)^\sharp=s$. In the ramified Witt ring $A_K=W_K(S)$,
$[x]$ denotes the Teichm\"uller lift of $x$. Here the Witt operations
are defined using the ghost polynomials
\[
 g_h(X)=\sum_{i=0}^h\pi_K^i X_i^{q_K^{h-i}}\qquad(h\ge0)
\]
over $\mathcal O_K$ and then specialized to $S$ via the residue field.
Choose $\pi_K^\flat$ over $\pi_K$ and set
\[
 \xi_K=\pi_K-[\pi_K^\flat],\qquad
 \mathcal D_K=A_K[1/p]/(\xi_K^2).
\]

\begin{lemma}[Local comparison]\label{lem:local-input}
With the above notation, $A_K$ is an integral domain and
$A_K/\pi_K A_K=S$. Each $u\in A_K$ has a unique expansion
$u=\sum_{i\ge0}\pi_K^i[u_i]$ with $u_i\in S$. The evaluation map
and Gauss valuation are given by
\[
 \theta_K(u)=\sum_{i\ge0}\pi_K^i u_i^\sharp,
 \qquad G_K(u)=\min_{i\ge0}\{i\nu(\pi_K)+\nu(u_i^\sharp)\}.
\]
The map $\theta_K$ is a surjective $\mathcal O_K$-algebra homomorphism
onto $\mathcal O_{\C_p}$ with kernel $(\xi_K)$. Moreover,
\[
 \nu(\theta_K(u))\ge G_K(u),\quad
 G_K(\xi_K)=\nu(\pi_K),\quad G_K|_{\mathcal O_K}=\nu.
\]
For each finite extension $J/K$ in $\C_p$ the comparison map
$\phi:A_K\to A_J$ is an $\mathcal O_K$-algebra homomorphism.
It preserves Teichm\"uller lifts, satisfies $\theta_J\phi=\theta_K$,
and is compatible with towers and choices of uniformizer. It is an
isomorphism preserving the Gauss valuation if $J/K$ is unramified.
In general,
\[
 \phi(\xi_K)=\eta\xi_J,\qquad
 \nu(\theta_J\eta)=\nu(\mathfrak D_{J/K}),
 \qquad \eta\in A_J,
\]
where $\mathfrak D_{J/K}$ is the relative different and its valuation
means that of a generator.

Evaluation induces a surjection $\mathcal D_K\to\C_p$ with
square-zero kernel. The inclusion $\overline{\Q}_p\hookrightarrow\C_p$
admits a unique $\Q_p$-algebra lift into $\mathcal D_K$, compatible
with the comparison maps. The natural map
$A_K/(\xi_K^2)\to\mathcal D_K$ is injective.
\end{lemma}

For integral algebraic $s$ denote this canonical lift by $s_{\rm can}$.
For a chosen $s^\flat$ one can write
\[
 s_{\rm can}=[s^\flat]+\xi_K b_s\quad\text{in }\mathcal D_K.
\]
The evaluated first-order coefficient $\theta_K b_s$ is independent
of the representative $b_s$ (for the fixed choice of $s^\flat$),
but its valuation can be negative. Multiplication by $s_{\rm can}$,
expressed in the two layers relative to compatible brackets, gives
\[
 \begin{pmatrix}s&0\\\theta_K b_s&s\end{pmatrix}.
\]
Thus a bound on the value of $s$ and a bound on its first-order
coefficient are both required in the global comparison.

The second external result is \cite[Theorem~3.5]{EMW}, with the
arithmetic data and normalizations of \cite[Definitions~3.1--3.4]{EMW}.
We give its hypotheses together with the inequality.

\begin{lemma}[Spectral height inequality]\label{lem:spectral-input}
Let $F\subset E$ be number fields with $E/\Q$ Galois and $E$ totally
imaginary. Write
\[
 f=[F:\Q],\qquad k=[E:F]\ge2,\qquad e_E=[E:\Q]=fk,
 \qquad D_F=\frac{\log|\operatorname{disc}F|}{f}.
\]
For every finite place $v\mid p$ of $E$ use
$n_v=[E_v:\Q_p]/e_E$ and $\nu_v=-\log|\cdot|_v$, where $|p|_v=p^{-1}$.
In particular, $\sum_{v\mid p}n_v=1$.
For $I=[\iota_0,\iota_1]$ with $0<\iota_0<\iota_1$, write
\[
 \mathcal B=\log(\iota_1/\iota_0),\qquad R=1/\iota_0-1/\iota_1 .
\]
Let $\gamma_{\rm E}$ be Euler's constant. The archimedean parameter
$\Theta$ must satisfy
\begin{equation}\label{eq:theta}
 \Theta\ge
 \frac{u(1-\gamma_{\rm E}+\log(u/(u-1)))+\log(u-1)}{2(u-1)}
 -\tfrac12\log(2\pi\exp(1)),\qquad u=\iota_1/\iota_0 .
\end{equation}

Take a nonzero row $\lambda\in\mathcal O_E^2$. The matrix $\mathcal T$
with rows $\tau(\lambda)$ for $\tau\in\Gal(E/F)$ must have rank two,
including all rows with their multiplicities. At every finite $v$
fix a flag basis $(\alpha_v,\beta_v)$ in $\mathrm{GL}_2(\mathcal O_F)$
and write
\[
 \lambda=r_v(\alpha_v+s_v\beta_v),\qquad r_v\in E^\times,\quad s_v\in E.
\]
Choose $w_v\ge0$, $C_v\ge0$ and $D'_v\le C_v$, all zero off a finite
set, with $\nu_v(s_v)\ge C_v$. For \emph{every} embedding inducing
$v$, let $F_0$ be the corresponding completion of $F$. There must
be a choice of roots of $s_v$ such that in $\mathcal D_{F_0}$
\[
 (s_v)_{\rm can}=[s_v^\flat]+\xi_{F_0}b_v,\qquad
 \nu_v(\theta_{F_0}b_v)\ge D'_v .
\]
The condition includes the places with $w_v=0$. The stability
requirement is
\[
 W=\sum_{v\nmid\infty}n_vw_v,\qquad
 \rho=\tfrac12W-\max_{\ell}\sum_{F\alpha_v=\ell}n_vw_v>R/f ,
\]
where $\ell$ ranges over the lines in $F^2$ and the inner sum is over finite places.

At each complex embedding $\sigma$ set
$\Xi_\sigma=I_2+\exp(-4\mathcal B/e_E)\sigma(\mathcal T)^*\sigma(\mathcal T)$,
where $*$ denotes conjugate transpose. With the average taken over
all embeddings into $\C$, the quantities at infinity are
\[
 J_0=\tfrac12\avg_\sigma\log\det\Xi_\sigma,\qquad
 S_v=\tfrac12J_0+\avg_\sigma\log\|\sigma(\alpha_v)\Xi_\sigma^{-1/2}\|_2 .
\]
At a finite $v$ put $\delta_v^0=\min_i\nu_v(\lambda_i)$ and define
\[
 \Psi_v=\int_I
 \min\{2w_v,\,2C_v/u,\,w_v+D'_v/u\}\,\frac{du}{u}
          -\mathcal B w_v .
\]
Under these conditions, one has
\begin{equation}\label{eq:emw}
 \sum_{v\nmid\infty}n_v(\Psi_v+2R\delta_v^0-fw_vS_v)
 \le R(J_0+2\mathcal B/f+4\mathcal B/e_E+2D_F+4\Theta).
\end{equation}
\end{lemma}

For clarity, $J_0$ is denoted by $j_\lambda$ in~\cite{EMW}, while
our $\mathcal B,C_v,D'_v,\delta_v^0$ correspond to its
$B,c_v,d_v,\delta_v$, respectively. When $w_v=0$, the local term is
$\Psi_v=R\min(0,D'_v)$. Thus places of weight zero cannot be omitted
without checking the first-order bound. We now construct all the data
in Lemma~\ref{lem:spectral-input} and verify its hypotheses.

\subsection{Twelve directions over a quadratic field}

Return to $F=\Q(\sqrt3)$ and the field $E$ of Section~\ref{sec:cover}.
Following the coordinates in the progression argument of \cite{EMW}, put
\[
 \zeta=\exp(\pi i/6),\qquad
 P_0=\begin{pmatrix}1&\zeta\\1&\zeta^{-1}\end{pmatrix},
 \qquad L(t)=(t,1)P_0 .
\]
The matrix has determinant $-i$ and preserves the local sup norm at
every finite place. We use the projective row $[L(\omega)]$. The
representative $\lambda$ will be specified at infinity.

There are explicit integral bases for the targets. For $0\le j\le12$ put
\[
 \alpha_j=(1+\zeta)^{-j}L(\zeta^j).
\]
Since $\overline{L(\zeta^j)}=\zeta^{-j}L(\zeta^j)$, these rows are
fixed by complex conjugation and lie in $F^2$.
Both $1+\zeta$ and $1-\zeta$ are units by $\Phi_{12}(\pm1)=1$.
Thus the rows are integral and
\[
 \det\begin{pmatrix}\alpha_j\\\alpha_{j+1}\end{pmatrix}
 =(1+\zeta)^{-(2j+1)}\zeta^j(1-\zeta)\det P_0
\]
is a unit of $\mathcal O_F$ for $0\le j<12$.

Choose $j$ so that $\zeta^j$ attains $C_v$. Use the ordered basis
$(\alpha_j,\alpha_{j+1})$ at $v$. The valuation of the determinant
of $L(\omega)$ and $\alpha_j$, after subtracting
$\min(0,\nu_v(\omega))$, is precisely $C_v$. For $\alpha_{j+1}$
the corresponding value is zero. Indeed, if $C_v>0$ the two adjacent
targets differ by a unit, and if $C_v=0$ every normalized proximity
vanishes. Taking the ratio of these two determinants gives the
coordinate $s_v$ up to sign and shows $\nu_v(s_v)=C_v$.
None of the determinants vanishes since $\omega^{12}=q<0$.

\subsection{The local contribution}

At an active place we will have $w_v=C_v>0$ and $D'_v\ge C_v/2$.
In the coordinates given by $P_0^{-1}$, the mean logarithmic norm
of each target is $\tfrac12\log2$. Since $f=2$, we subtract
$w_v\log2$ from the local gain and estimate the error in this
subtraction at infinity. For $g(u)=\min\{u,1/2,2-u\}$, the definition
of $\Psi_v$ gives
\[
 \frac{\Psi_v-w_v\log2}{C_v}
 \ge \int_I g(u)\,\frac{du}{u^2}-\log2 .
\]
For $\iota_0<1/2$ and $3/2<\iota_1<2$, splitting the integral at
$1/2$ and $3/2$ gives $2-2/\iota_1+\log(3/(8\iota_0\iota_1))$
after the subtraction. We choose endpoints with product $3/8$,
\[
 I=[5/24,9/5],\qquad R=\frac{191}{45},\qquad
 \mathcal B=\log(216/25),\qquad Y=\frac89 .
\]
The logarithm cancels and we obtain
\begin{equation}\label{eq:gain}
 \Psi_v-w_v\log2\ge YC_v,\qquad
 \frac YR-\frac{2}{12}=\frac{49}{1146}>0 .
\end{equation}
If every positive contact were active, \eqref{eq:balance} would give
a gain of at least $(Y/R)(H-\log12)$ after division by $R$.
The main cost in \eqref{eq:emw} will be $2h(\omega)=H/6$.
The difference in \eqref{eq:gain} allows for inactive places
and the error at infinity.
The strict positivity of this difference is the reason for using
a cover of degree twelve.
We take $\Theta=-9/10$, which satisfies
\eqref{eq:theta} since its right side is less than $-0.97$
at $u=216/25$.

\subsection{Local coefficients and weights}

We compute the first-order coefficient over a field containing the
local coordinate and then descend to the completion of \(F\).
Only one of the two twelfth roots is needed for this calculation.

Fix \(v\mid p\) and an embedding of \(E\) into \(\C_p\) inducing \(v\).
Write \(K=F_0\) for the completion of \(F\) in this embedding and put
\[
 J=K(\zeta,\sqrt B,\sqrt G,\omega),\qquad
 e_v=e(J/\Q_p),\qquad m_v=e(J/K).
\]
The field \(J\) contains \(s_v\), since the flag basis is defined
over \(F\) and the projective point is represented by \(L(\omega)\).
The first three adjunctions have degrees dividing \(2\) each,
as \(\zeta+\zeta^{-1}\in K\). The field they generate contains
\(\mu_{12}\) and \(q\), so the last adjunction has degree dividing
\(12\). Thus \(m_v\mid[J:K]\mid96\). These ramification indices
are independent of the embedding inducing \(v\), since the fields
are completions of fixed subfields of \(E\) at the restrictions of \(v\).

Put \(t=C_v/\log p\) and \(\kappa_p=1+v_p(96)\). We claim that we may take
\begin{equation}\label{eq:local-coefficient}
 D'_v=\bigl(\max\{t,1/e_v\}-\kappa_p\bigr)\log p .
\end{equation}
We use the integral rings \(A_K,A_J\) and their first-order
quotients \(\mathcal D_K,\mathcal D_J\) from Lemma~\ref{lem:local-input}.
Choose any compatible system \(s_v^\flat\) of \(p\)-power roots of
\(s_v\). In \(\mathcal D_K\) write
\[
 (s_v)_{\mathrm{can}}-[s_v^\flat]=\xi_K b_v .
\]
In \(\mathcal D_J\) the canonical lift of \(s_v\) agrees with the
scalar \(s_v\in\mathcal O_J\) by uniqueness. The difference
\(s_v-[s_v^\flat]\) in \(A_J\) lies in the kernel of \(\theta_J\).
Consequently
\[
 u_v=\frac{s_v-[s_v^\flat]}{\xi_J}\in A_J .
\]
Both terms in the numerator have Gauss valuation \(C_v\), and
the Gauss valuation of \(\xi_J\) is \((\log p)/e_v\).
Evaluation therefore gives
\[
 \nu_v(\theta_J u_v)\ge
 \max\{0,C_v-(\log p)/e_v\}.
\]
The comparison map \(\phi\) of the same lemma preserves brackets
and canonical lifts. It satisfies
\[
 \phi(\xi_K)=\eta\xi_J,\qquad
 \nu_v(\theta_J\eta)=\nu_v(\mathfrak D_{J/K}),
\]
where \(\mathfrak D_{J/K}\) denotes the relative different.
Comparing the coefficients of \(\xi_J\) modulo \(\xi_J^2\) gives
\(\theta_Ju_v=(\theta_J\eta)(\theta_K b_v)\). Hence
\[
 \nu_v(\theta_K b_v)\ge
 \max\{0,C_v-(\log p)/e_v\}-\nu_v(\mathfrak D_{J/K}).
\]

To bound the different, pass to the maximal unramified subextension
of \(J/K\). Over this subextension a uniformizer \(\pi\) of \(J\)
has an Eisenstein polynomial \(P\) of degree \(m_v\), and the
different is generated by \(P'(\pi)\). Indeed, the powers of \(\pi\)
of degrees below \(m_v\) form an integral basis. Dividing this basis
by \(P'(\pi)\) gives a basis of the trace-dual lattice, since by
Lagrange interpolation the trace of \(f(\pi)/P'(\pi)\) is the
coefficient of \(X^{m_v-1}\) in the remainder of \(f\) modulo \(P\).
The nonzero terms of \(P'(\pi)\) have distinct orders modulo \(m_v\)
in the valuation with \(\pi\) of order one. The leading term gives
\[
 \frac{\nu_v(\mathfrak D_{J/K})}{\log p}
 \le v_p(m_v)+\frac{m_v-1}{e_v}
 \le \kappa_p-\frac1{e_v}.
\]
This proves \eqref{eq:local-coefficient} for every embedding
inducing \(v\), with \(D'_v\le C_v\).

We choose the weights by
\[
 w_v=
 \begin{cases}
 C_v & \text{if }t\ge 2\kappa_p,\\
 0   & \text{if }t<2\kappa_p .
 \end{cases}
\]
At an active place we have \(D'_v\ge C_v/2\), so \eqref{eq:gain}
gives \(\Psi_v-w_v\log 2\ge YC_v\). At an inactive place
\(\Psi_v=R\min\{0,D'_v\}\). Writing \(x_+=\max\{x,0\}\), we obtain
\begin{equation}\label{eq:inactive-loss}
 \frac{YC_v-\Psi_v}{\log p}
 =Yt+R\bigl(\kappa_p-\max\{t,1/e_v\}\bigr)_+
 \le R\kappa_p .
\end{equation}
For \(t\le\kappa_p\) the last bound follows from \(Y<R\).
For \(\kappa_p<t<2\kappa_p\) it follows from \(2Y<R\).

Suppose first that \(p\nmid6D\). The reciprocal trace identities
show that \(U,V\) are units at \(v\). Adjoining a twelfth root
of a unit is unramified here, since the reduced polynomial has
only simple roots. The extension generated by \(\zeta\) is also
unramified. The two square roots contribute ramification index
at most two, since tame inertia is cyclic and their Galois group
has exponent dividing two. Thus \(e_v\le2\), and \(e_v=1\)
if \(p\nmid G\), since \(B\mid G\).
For \(p\nmid6DG\), \eqref{eq:contacts} gives \(t=0\) or
\(t\ge2\). At an inactive place over such a prime we have
\(C_v=D'_v=0\). In particular all three data \(w_v,C_v,D'_v\)
vanish outside a finite set, since a positive contact requires
\(\nu_v(q-1)>0\).

For \(p\mid G\), still with \(p\nmid6D\), the possible inactive
values of \(t\) are \(0,1/2,1,3/2\). In this order the bounds
for the left side of \eqref{eq:inactive-loss} are
\[
 \frac R2,\qquad \frac{R+Y}{2},\qquad Y,\qquad \frac{3Y}{2}.
\]
Only the second exceeds \(R/2\), and \eqref{eq:contacts} shows
that \(t=1/2\) requires \(v_p(B)=1\).
For \(p>3\) dividing \(D\) we use \eqref{eq:inactive-loss}
with \(\kappa_p=1\). At \(2\) and \(3\) the total loss is at most
\[
 R(6\log 2+2\log 3)<27 .
\]
Summing over \(v\), using \(\sum_{v\mid p}n_v=1\), now gives
\begin{equation}\label{eq:loss}
 Y\mathcal C-\sum_{v\nmid\infty} n_v(\Psi_v-w_v\log 2)
 \le R\log D+\frac R2\log G+\frac Y2\log B+27 .
\end{equation}

It remains to check stability. Put \(W=\sum_{v\nmid\infty}n_vw_v\).
All positive contacts discarded by our choice of weights lie
above primes dividing \(6DG\). By the thresholds for \(t\),
\[
 \mathcal C-W
 \le 2\log(DG)+12\log2+4\log3<12\log c+13,
\]
since \(D<c^2\) and \(G<c^4\). By \eqref{eq:balance} no line
receives weight greater than \(H/12+\log2\). Hence
\[
 \rho\ge\frac W2-\frac H{12}-\log2
 >\frac5{12}H-6\log c-9>\frac R2 .
\]
The last inequality follows from \(H>\tfrac12\log(4bd)\)
and \(d\ge(100ac)^{150}\).
\subsection{Archimedean estimates}

We choose a representative whose first coordinate is the same at every
embedding. Take a positive integer \(N\ge M\) clearing the denominators in
\[
 \lambda=N\frac{L(\omega)}{1+\omega}\in\mathcal O_E^2.
\]
This scaling preserves the local coordinates. Since \(P_0\) is unimodular
at every finite place, the product formula gives
\begin{align*}
 \sum_{v\nmid\infty}n_v\delta_v^0
 &=\log N-\sum_{v\nmid\infty}n_v\log\max(1,|\omega|_v)
          -\sum_{v\mid\infty}n_v\log|1+\omega|_v\\
 &\ge \log N-\frac H{12}-\log(1+M^{-1}).
\end{align*}
Indeed, \(h(\omega)=H/12\) and at infinity
\(|1+\omega|_v\le(1+M^{-1})\max(1,|\omega|_v)\).

Fix an embedding \(\sigma\) of \(E\) into \(\C\) and put \(P=\sigma(P_0)\).
For \(\tau\in\Gal(E/F)\) write
\[
 \sigma\tau(\lambda)P^{-1}=N u(t_\tau),\qquad
 u(t)=\frac{(t,1)}{1+t}.
\]
As \(\tau\) fixes or interchanges the rows of \(P_0\), the ratio \(t_\tau\)
is \(\sigma\tau(\omega)\) or its inverse. Thus \(|t_\tau|>M\) or
\(|t_\tau|<M^{-1}\). Since \(F\) is totally real and complex conjugation
interchanges the rows of \(P\), the multiset of ratios is invariant under
\(t\mapsto1/\overline t\). The two ratios in each pair are distinct,
so \(\mathcal T\) has rank two.

Put
\[
 \mathcal H=\frac2k\sum_{\tau}u(t_\tau)^*u(t_\tau).
\]
The pairing makes the diagonal entries equal. Taking the trace and
computing the upper off-diagonal entry give
\[
 \mathcal H_{11}-1=-\frac2k\sum_\tau
   \frac{\operatorname{Re}t_\tau}{|1+t_\tau|^2},\qquad
 \mathcal H_{12}=\frac2k\sum_\tau
   \frac{\overline{t_\tau}}{|1+t_\tau|^2}.
\]
Since \(|t_\tau|/|1+t_\tau|^2\le M/(M-1)^2\), we have
\(\|\mathcal H-I_2\|\le4M/(M-1)^2\) in the operator norm.
Writing \(\Xi_\sigma\) for the graph matrix at \(\sigma\), we obtain
\[
 Q_\sigma=(P^{-1})^*\Xi_\sigma P^{-1}
          =(P^{-1})^*P^{-1}+Z\mathcal H,\qquad
 Z=\frac{kN^2}{2}\exp(-4\mathcal B/e_E).
\]
Here \(|\det P|=1\) and \(\|P^{-1}\|^2\le4\). Since \(e_E\ge4\),
\(k\ge2\) and \(N\ge M\ge100\), it follows that
\[
 \|Z^{-1}Q_\sigma-I_2\|
 \le\frac{4M}{(M-1)^2}+\frac{35}{N^2}
 \le\eta,\qquad \eta=\frac8M.
\]
In particular, \(\det\Xi_\sigma=\det Q_\sigma\le Z^2(1+\eta)^2\),
whence \(J_0\le\log Z+\log(1+\eta)\).

For each target row \(\alpha_v=\alpha_j\), the unit
\((1+\zeta)^{-j}\) has mean logarithmic absolute value zero. Thus
\(\avg_\sigma\log\|\sigma(\alpha_v)P^{-1}\|_2=\tfrac12\log2\).
Using the least eigenvalue of \(Q_\sigma\) in
\[
 \|\sigma(\alpha_v)\Xi_\sigma^{-1/2}\|_2^2
 =(\sigma(\alpha_v)P^{-1})Q_\sigma^{-1}(\sigma(\alpha_v)P^{-1})^*
 \le\frac{\|\sigma(\alpha_v)P^{-1}\|_2^2}{Z(1-\eta)}
\]
gives \(2S_v\le\log2+\log((1+\eta)/(1-\eta))\). Consequently
\[
 2S_v\le\log2+\frac{18}{M},\qquad
 J_0-2\sum_{v\nmid\infty}n_v\delta_v^0
 \le\frac H6+\log(k/2)-\frac{4\mathcal B}{e_E}+\frac{10}{M}.
\]
Substituting in \eqref{eq:emw} and using \(2D_F=\log12\) yields
\begin{equation}\label{eq:frame}
 \sum_{v\nmid\infty}n_v(\Psi_v-w_v\log2)
 \le R\left(\frac H6+\log(k/2)+\mathcal B+\log12+4\Theta\right)
     +\frac{10R+18W}{M}.
\end{equation}
\subsection{The height bound}

\begin{proof}[Proof of Proposition~\ref{prop:height}]
The preceding construction verifies the rank, integrality, local
coefficient and stability requirements of Lemma~\ref{lem:spectral-input}. We now
compare the lower bound in \eqref{eq:loss} with the upper bound in
\eqref{eq:frame}. Put
\[
 \delta=\frac Y2-\frac R{12}=\frac{49}{540}.
\]
By \eqref{eq:balance} we obtain
\begin{align*}
 2\delta H
 &\le R\log D+\frac R2\log G+\frac Y2\log B+27+Y\log12\\
 &\quad+R\bigl(\log(k/2)+\mathcal B+\log12+4\Theta\bigr)
          +\frac{10R+18W}{M}.
\end{align*}
The terms independent of $D,G,B$ have sum less than $60$. Indeed,
$Y\log12<3$, and $k\le576$ gives
\[
 R\bigl(\log(k/2)+\mathcal B+\log12+4\Theta\bigr)
 \le\frac{191}{45}\left(\log\frac{288\cdot216\cdot12}{25}
                         -\frac{18}{5}\right)<29.
\]
Also $W\le\mathcal C\le H+\log2<2\log d+\log2$ by
Lemma~\ref{lem:size}. Thus $(10R+18W)/M<1$, since
$M=\exp((\log d)/12)$ and $\log d>690$ by \eqref{eq:large}.

Finally $2H>\log(4bd)$, $D<ac$ and $G<(bc)^2$. Substituting these
bounds and multiplying by $540$ gives
\[
 49\log(bd)<2292\log(ac)+2532\log(bc)+32400.
\]
Subtracting $49\log b$ before using $b<c$, we find
\[
 49\log d<2292\log a+7307\log c+32400
           <7350\log(100ac).
\]
This contradicts \eqref{eq:large} and proves the proposition.
\end{proof}

\section{The upper bound for the index and proof of Theorem~\ref{thm:main}}\label{sec:mainproof}

\begin{proposition}\label{prop:spectral-index}
Under the spectral comparison assumptions of Proposition~\ref{prop:height},
the normalized Pell index $m$ of any irregular Diophantine quadruple
satisfies $m\leq98$.
\end{proposition}

\begin{proof}
Combining the Pell growth inequality~\eqref{pell:lower} with
Proposition~\ref{prop:height} gives
\[
 \frac{(4ac)^{2m}}{32a}<d<(100ac)^{150}.
\]
Taking logarithms, we obtain the upper bound for the index
\begin{equation}\label{eq:index-upper}
 2m\log(4ac)<150\log(100ac)+\log(32a).
\end{equation}
Since $32a\leq4ac$, it follows that
\[
 m<\frac{151}{2}+\frac{75\log25}{\log(4ac)}.
\]
By~\cite[Lemma~2.5]{HT}, we have $ac>4000$, so that
\[
 m<\frac{151}{2}+\frac{75\log25}{\log16000}<101.
\]
Thus $m\leq100$, and Lemma~\ref{pell:growth} gives $ac\geq10^4$.
Substituting this into the same inequality yields
\[
 m<\frac{151}{2}+\frac{75\log25}{\log40000}<99.
\]
The two numerical comparisons follow, respectively, from the integer
inequalities $25^{150}<16000^{51}$ and $25^{150}<40000^{47}$.
Therefore $m\leq98$.
\end{proof}

\begin{proof}[Proof of Theorem~\ref{thm:main}]
Suppose that $\{a,b,c,d\}$ with $a<b<c<d$ is an irregular
Diophantine quadruple. Proposition~\ref{prop:lower-index} and
Proposition~\ref{prop:spectral-index} give, for the same normalized
Pell index,
\[
 100\leq m\leq98,
\]
a contradiction.
\end{proof}

\section*{Acknowledgements}
The author is grateful to Professor Preda Mih\u{a}ilescu for his
help and encouragement, and to Professor Alain Togb\'e for many
years of fruitful collaboration. This work was supported by the
National Natural Science Foundation of China (Grant No. 12161001).

\section*{Acknowledgement of AI assistance}
OpenAI's ChatGPT was used primarily in developing the proof of the
height bound via arithmetic tensor geometry. It also assisted with
the arithmetic reductions, finite computations and preparation of
the manuscript. DeepSeek was used to review the mathematical proofs
and check their logical consistency. The author takes full
responsibility for the mathematical content of this paper.

\end{document}